\documentclass[11pt]{article}

\usepackage[a4paper,margin=1in]{geometry}

\usepackage{amsmath,amssymb,amsfonts,amsthm}

\usepackage{graphicx}
\usepackage{booktabs}
\usepackage{placeins}

\usepackage{algorithm}
\usepackage{algorithmic}

\usepackage{cite}
\usepackage[colorlinks=true,
            linkcolor=blue,
            citecolor=blue,
            urlcolor=blue]{hyperref}

\usepackage{authblk}
\newcommand{\bu}{\mathbf u}
\newcommand{\R}{\mathbb R}
\newcommand{\range}{\mathcal R}
\newcommand{\cond}{\operatorname{cond}}
\newcommand{\chol}{\operatorname{chol}}

\newcommand{\norm}[1]{\left\|#1\right\|_2}
\newcommand{\normF}[1]{\left\|#1\right\|_F}
\newcommand{\smin}{\sigma_{\min}}

\newtheorem{theorem}{Theorem}[section]
\newtheorem{lemma}[theorem]{Lemma}

\theoremstyle{definition}

\theoremstyle{remark}
\newtheorem{remark}[theorem]{Remark}

\numberwithin{equation}{section}
\numberwithin{figure}{section}
\numberwithin{table}{section}

\title{Block SVQB--Cholesky QR Algorithms for Tall-Skinny Orthogonalization}

\author[1,2]{Zhen Wang\thanks{Email: \texttt{wangzhen24@amss.ac.cn}.}}
\author[1,2]{Zhaotong Guo\thanks{Email: \texttt{guozhaotong@lsec.cc.ac.cn}.}}
\author[1,2]{Hehu Xie\thanks{Corresponding author. Email: \texttt{hhxie@lsec.cc.ac.cn}.}}

\affil[1]{SKLMS, NCMIS, Institute of Computational Mathematics, 
Academy of Mathematics and Systems Science, Chinese Academy of Sciences,
Beijing 100190, China}
\affil[2]{School of Mathematical Sciences, University of Chinese Academy of Sciences,
Beijing 100049, China}

\date{}

\begin{document}

\maketitle

\begin{abstract}
Cholesky QR is well suited to GPUs, but forming the Gram matrix can
compromise orthogonality or cause failure on ill-conditioned inputs.
We present BSCQR-BMGS and BSCQR-BCGS2 for tall-skinny matrices, using
one modified or two classical block Gram--Schmidt sweeps, respectively.
Both discard a projected block if its norm is negligible relative to the
input block norm. Within each surviving block, SVQB selects directions
by a relative Gram eigenvalue cutoff. Cholesky QR then refines the retained
basis globally or in blocks. For full rank inputs with equal block widths
and no truncation, we give sufficient conditions for final spectral
orthogonality and relative normwise reconstruction errors of order \(\bu\),
the unit roundoff.
In double precision tests with condition numbers up to \(10^{15}\), both
variants retain full rank, with Frobenius orthogonality errors below
\(1.5\times10^{-14}\) and relative reconstruction errors below
\(1.1\times10^{-15}\). Both recover every prescribed rank in tests with
duplicate columns. Among the implementations meeting the accuracy tolerance,
BSCQR-BMGS is fastest in all 42 timing tests on the A100 and 34 of 36 on
the RTX 4090D. At 200 columns and condition number \(10^6\), its speedup
over two passes of Cholesky QR (CholQR2) ranges from \(1.14\) to \(1.35\)
on the A100 and from \(1.65\)
to \(1.69\) on the RTX 4090D.
\end{abstract}

\noindent\textbf{Keywords:}
QR factorization, tall-skinny matrices, Cholesky QR, SVQB, block Gram--Schmidt,
rank deficiency, GPU computing.

\medskip

\noindent\textbf{Mathematics subject classification:}
65F25, 65F30, 65G50, 65Y05.

\section{Introduction}
\label{sec:introduction}

Orthogonalization is a fundamental kernel in numerical linear algebra, with
applications in least squares problems \cite{bjorck1996numerical}, Krylov
subspace methods \cite{saad2003iterative}, block eigensolvers
\cite{bai2000templates,li2023gcge}, and randomized low-rank approximation
\cite{halko2011finding}.  For a matrix
\(X\in\mathbb R^{m\times n}\) with full column rank, the thin QR factorization
\[
    X = QR,\qquad Q^\top Q=I,
\]
provides an orthonormal basis for its column space, with \(R\) upper triangular.
When \(m\gg n\), data movement and synchronization account for much of the
cost. For such tall-skinny matrices, an important design goal is to limit
communication while organizing the arithmetic around matrix operations
that run efficiently on GPUs \cite{demmel2012communication}.

Householder QR is backward stable
\cite{higham2002accuracy}.  In the standard blocked algorithm,
successive reflectors within each panel depend on one another, which can limit
GPU performance for tall-skinny matrices \cite{anderson2011gpu}.
Tall-skinny QR (TSQR) exposes parallelism by factoring row blocks
independently and combining their triangular factors in a reduction
tree \cite{demmel2012communication,thies2026implementation}.
Block Gram--Schmidt instead builds the basis a group of columns at a
time, organizing projections and updates as matrix multiplications.
Its stability depends
on the projection scheme, the block normalization, and the use of
reorthogonalization
\cite{jalby1991stability,barlow2013reorthogonalized,carson2022overview}.

Cholesky QR (CholQR) is particularly attractive for GPU computation.  It forms
\(G=X^\top X\), computes \(G=R^\top R\), and obtains \(Q=XR^{-1}\), so its dominant
work consists of matrix multiplication and triangular solves.  Forming the
Gram matrix, however, squares the condition number, and the loss of
orthogonality typically scales as \(\bu\cond^2(X)\), where \(\bu\) denotes
the unit roundoff.  CholeskyQR2 (CholQR2) applies CholQR twice to recover \(O(\bu)\)
orthogonality when the input is sufficiently well conditioned
\cite{fukaya2014cholqr2,yamamoto2015roundoff}.  Extensions include
accumulation in higher precision \cite{yamazaki2015mixed}, shifted Gram matrices
\cite{fukaya2020shifted,fan2025improved}, LU preconditioning
\cite{terao2020lu}, and randomized preconditioning
\cite{fan2021randomized,higgins2025randcholqr}.  Balabanov also developed a
rank-revealing randomized Cholesky QR variant \cite{balabanov2022randomized},
while Garrison et al.\ combined randomized preconditioning with mixed
precision for GPU computation \cite{garrison2026mrcqr}.

CholQR can also serve as the normalization step in a block Gram--Schmidt
method. This confines each Cholesky factorization to a small Gram matrix
while retaining matrix multiplication for projections between blocks.
Tom\'as and Quintana-Ort\'i
\cite{tomas2019cholgs} combined local CholQR with block Gram--Schmidt in
QRF-CBGS and its two-pass variant QRF-CBGS2, denoted here by CBGS and
CBGS2.
Barlow \cite{barlow2024reorthogonalized} established conditional
backward stability for reorthogonalized block classical Gram--Schmidt methods
using TSQR kernels based on Cholesky QR.

Rank deficiency presents an additional challenge because a Cholesky
factorization requires a positive definite Gram matrix.  The singular vector
QB (SVQB) procedure
of Stathopoulos and Wu \cite{stathopoulos2002block} instead normalizes a block
through an eigendecomposition of the diagonally scaled Gram matrix.
Their algorithm raises small eigenvalues to a positive threshold, and they
also suggest discarding the associated directions. In their LOBPCG
implementation, Duersch et al.\ \cite[Algorithm~6]{duersch2018lobpcg} select directions
within an SVQB block by a relative eigenvalue cutoff on its diagonally
scaled Gram matrix.

When constructing a factorization one block at a time, we must also decide
whether an incoming block adds any direction to the existing basis.
If the preceding columns already span the entire block, its computed
projection residual may consist entirely of roundoff. If the largest Gram
eigenvalue is positive, a cutoff set to a fraction of that eigenvalue
still retains at least one direction. We therefore first compare the
spectral norm of the residual with the Frobenius norm of the incoming block
and discard the entire residual if it is negligible on that scale. Only
then do we apply a relative eigenvalue cutoff within a surviving block.

The resulting block SVQB--Cholesky QR algorithms differ in how they form
the projection residual.
BSCQR-BMGS projects each new block successively against earlier basis
blocks. BSCQR-BCGS2 projects twice against the entire preceding basis.
Both retain the projection coefficients even when a residual is discarded.
The resulting \(r\times n\) factor therefore represents all \(n\) input
columns in the retained basis. A final global CholQR or CBGS sweep
refines the assembled basis.

Section~\ref{sec:proposed-bscqr} describes both algorithms and their costs.
For full rank inputs without truncation, Section~\ref{sec:stability-bscqr}
relates preprocessing accuracy to block conditioning and subspace separation
and gives sufficient conditions for \(O(\bu)\) final orthogonality and
relative reconstruction errors. Section~\ref{sec:numerical-experiments}
compares accuracy, rank recovery, and runtime on two GPUs.

\section{The Proposed BSCQR Algorithms}
\label{sec:proposed-bscqr}

Let \(X\in\R^{m\times n}\), \(m\gg n\), be partitioned as
\begin{equation}
X=[X_1,\ldots,X_p],\qquad
X_i\in\R^{m\times b_i},\qquad \sum_{i=1}^p b_i=n.
\label{eq:X-partition-alg}
\end{equation}
The algorithms compute \(Q\in\R^{m\times r}\) and
\(R\in\R^{r\times n}\) such that \(Q^\top Q\approx I_r\) and \(X\approx QR\).
Here \(r=\sum_i r_i\), where \(r_i\le b_i\) is the number of directions
retained after projecting \(X_i\) against the preceding basis.
The reconstruction factor \(R\) has zero blocks below its block diagonal, with row block sizes \(r_i\)
and column block sizes \(b_i\).

\subsection{Local Rank Selection and Normalization}

Let \(A\) be the residual after projecting \(X_i\) against the preceding
basis, and let \(s_i=\normF{X_i}\). Algorithm~\ref{alg:svqb} forms the
unscaled Gram matrix \(G=A^\top A=U\Lambda U^\top\). The absolute
criterion discards the entire residual if \(\norm A\le\theta_{\rm abs}s_i\).
Otherwise the relative criterion retains the directions satisfying
\begin{equation}
\lambda_j(G)>\tau,\qquad \tau=\theta_{\rm rel}\lambda_{\max}(G).
\label{eq:svqb-threshold}
\end{equation}
The corresponding cutoff for the singular values of \(A\) is
\(\sqrt{\theta_{\rm rel}}\,\sigma_{\max}(A)\).
In exact arithmetic, the outcomes of the absolute and relative criteria
are invariant under nonzero rescaling of \(X_i\).
With the retained eigenvectors in \(U_r\) and eigenvalues in
\(\Lambda_r\), the local factors are
\[
Q=AU_r\Lambda_r^{-1/2},\qquad R=\Lambda_r^{1/2}U_r^\top .
\]

\begin{algorithm}[!htb]
\caption{SVQB with absolute and relative truncation criteria}
\label{alg:svqb}
\begin{algorithmic}[1]
\REQUIRE \(A\in\R^{m\times b}\), input scale \(s_i\), tolerances \(\theta_{\rm rel},\theta_{\rm abs}\ge0\)
\ENSURE \(Q\in\R^{m\times r}\), \(R\in\R^{r\times b}\)
\STATE Form \(G=A^\top A\) and compute \(G=U\Lambda U^\top \).
\STATE Set \(\lambda_+=\max\{\lambda_{\max}(G),0\}\).
\IF{\(\sqrt{\lambda_+}\le\theta_{\rm abs}s_i\)}
    \RETURN \(Q\in\R^{m\times0}\), \(R\in\R^{0\times b}\).
\ENDIF
\STATE Set \(\mathcal I=\{j:\lambda_j(G)>\theta_{\rm rel}\lambda_+\}\) and \(r=|\mathcal I|\).
\STATE Set \(U_r=U(:,\mathcal I)\) and \(\Lambda_r=\Lambda(\mathcal I,\mathcal I)\).
\STATE Compute \(Q=(AU_r)\Lambda_r^{-1/2}\) and \(R=\Lambda_r^{1/2}U_r^\top \).
\RETURN \(Q,R\)
\end{algorithmic}
\end{algorithm}

For a matrix \(A\) with full column rank, CholQR computes
\begin{equation}
G=A^\top A,\qquad R=\chol(G),\qquad Q=AR^{-1}.
\label{eq:cholqr-kernel}
\end{equation}
CBGS applies CholQR within each block and block modified Gram--Schmidt
between blocks \cite{tomas2019cholgs}.  Algorithm~\ref{alg:cbgs} describes
one sweep; in BSCQR, its input is the basis produced by preprocessing.

\begin{algorithm}[!htb]
\caption{CBGS with local CholQR}
\label{alg:cbgs}
\begin{algorithmic}[1]
\REQUIRE \(A=[A_1,\ldots,A_s]\) with nonempty column blocks
\ENSURE \(Q=[Q_1,\ldots,Q_s]\), \(R\)
\STATE Initialize \(Q=[\ ]\) and \(R=0\).
\FOR{\(i=1,\ldots,s\)}
    \STATE Set \(Y=A_i\).
    \FOR{\(j=1,\ldots,i-1\)}
        \STATE Compute \(R_{ji}=Q_j^\top Y\) and update \(Y=Y-Q_jR_{ji}\).
    \ENDFOR
    \STATE Compute \([Q_i,R_{ii}]={\rm CholQR}(Y)\) using \eqref{eq:cholqr-kernel}.
    \STATE Append \(Q_i\) to \(Q\).
\ENDFOR
\RETURN \(Q,R\)
\end{algorithmic}
\end{algorithm}

\subsection{The BSCQR Framework}

BSVQB-BMGS projects each incoming block against earlier basis blocks in
succession. BSVQB-BCGS2 projects twice against the entire preceding basis.
Both normalize the residual by SVQB. Cholesky QR postprocessing gives
BSCQR-BMGS and BSCQR-BCGS2, respectively.

In \(R_{\rm pre}\) (Algorithm~\ref{alg:bsvqb}), the off-diagonal blocks
store projection coefficients and each diagonal block is a dense
\(r_i\times b_i\) factor \(R_{ii}^{\rm pre}=\Lambda_{i,r_i}^{1/2}U_{i,r_i}^\top\).
Even when \(r_i=0\), the projection coefficients for \(X_i\) are retained.

\begin{algorithm}[!htb]
\caption{BSVQB preprocessing}
\label{alg:bsvqb}
\begin{algorithmic}[1]
\REQUIRE \(X=[X_1,\ldots,X_p]\), projection type
\({\tt BGS}\in\{{\tt BCGS2},{\tt BMGS}\}\), \(\theta_{\rm rel}\), \(\theta_{\rm abs}\)
\ENSURE \(Q_{\rm pre}=[Q_1,\ldots,Q_p]\), \(R_{\rm pre}\)
\STATE Initialize \(Q_{\rm pre}=[\ ]\); set blocks of \(R_{\rm pre}\) below the block diagonal to zero.
\FOR{\(i=1,\ldots,p\)}
    \STATE Set \(A_i=X_i\).
    \IF{\(i>1\) and \({\tt BGS}={\tt BCGS2}\)}
        \STATE Set \(Q^{(i-1)}=[Q_1,\ldots,Q_{i-1}]\).
        \STATE Compute \(C_i^{(1)}=(Q^{(i-1)})^\top A_i\) and update \(A_i=A_i-Q^{(i-1)}C_i^{(1)}\).
        \STATE Compute \(C_i^{(2)}=(Q^{(i-1)})^\top A_i\) and update \(A_i=A_i-Q^{(i-1)}C_i^{(2)}\).
        \STATE Set \(R_{1:i-1,i}^{\rm pre}=C_i^{(1)}+C_i^{(2)}\).
    \ELSIF{\(i>1\) and \({\tt BGS}={\tt BMGS}\)}
        \FOR{\(j=1,\ldots,i-1\)}
            \STATE Compute \(C_{ji}=Q_j^\top A_i\) and update \(A_i=A_i-Q_jC_{ji}\).
            \STATE Set \(R_{ji}^{\rm pre}=C_{ji}\).
        \ENDFOR
    \ENDIF
    \STATE Compute \([Q_i,R_{ii}^{\rm pre}]={\rm SVQB}(A_i;\normF{X_i},\theta_{\rm rel},\theta_{\rm abs})\) using Algorithm~\ref{alg:svqb}.
    \STATE Append \(Q_i\) to \(Q_{\rm pre}\).
\ENDFOR
\RETURN \(Q_{\rm pre},R_{\rm pre}\)
\end{algorithmic}
\end{algorithm}

Algorithm~\ref{alg:bscqr} returns empty factors if \(r=0\) and applies
global CholQR if \(0<r<n_{\rm th}\). For \(r\ge n_{\rm th}\), one CBGS
sweep processes the retained columns in consecutive blocks of the
preprocessing width, with a shorter final block if needed. The two stages give
\[
X\approx Q_{\rm pre}R_{\rm pre},\qquad
Q_{\rm pre}\approx Q_{\rm out}R_{\rm post},\qquad
R_{\rm out}=R_{\rm post}R_{\rm pre}.
\]
Since \(R_{\rm post}\) is upper triangular, \(R_{\rm out}\) preserves
the block structure of \(R_{\rm pre}\).

\begin{remark}[Reconstruction error from truncation]
\label{rem:truncation-error}
In exact arithmetic, let \(A_i\) be the projected block and \(U_i\) the
matrix of retained Gram eigenvectors, with no columns if the entire block
is discarded. The projection coefficients in \(R_{\rm pre}\) reproduce
\(X_i-A_i\), and the local SVQB factors reproduce \(A_iU_iU_i^\top\).
Hence the residual in block column \(i\) is \(E_i=A_i(I-U_iU_i^\top)\).
Its spectral norm is at most \(\theta_{\rm abs}\normF{X_i}\) for a
discarded block and at most \(\sqrt{\theta_{\rm rel}}\norm{A_i}\) otherwise.
Since postprocessing preserves the product in exact arithmetic,
\[
\normF{X-Q_{\rm out}R_{\rm out}}^2
=\sum_{i=1}^p\normF{E_i}^2
=\sum_{i=1}^p\sum_{j\in\mathcal D_i}\lambda_j(A_i^\top A_i),
\]
where \(\mathcal D_i\) indexes the discarded directions in block \(i\).
\end{remark}

\begin{algorithm}[!htb]
\caption{BSCQR with adaptive postprocessing}
\label{alg:bscqr}
\begin{algorithmic}[1]
\REQUIRE \(X=[X_1,\ldots,X_p]\), projection type \({\tt BGS}\),
\(\theta_{\rm rel}\), \(\theta_{\rm abs}\), and threshold \(n_{\rm th}>0\)
\ENSURE \(Q_{\rm out}\in\R^{m\times r}\), \(R_{\rm out}\in\R^{r\times n}\)
\STATE Compute \([Q_{\rm pre},R_{\rm pre}]={\rm BSVQB\text{-}BGS}(X;\theta_{\rm rel},\theta_{\rm abs})\)
using Algorithm~\ref{alg:bsvqb}.
\STATE Set \(r=\operatorname{cols}(Q_{\rm pre})\).
\IF{\(r=0\)}
    \RETURN \(Q_{\rm out}\in\R^{m\times0}\), \(R_{\rm out}\in\R^{0\times n}\).
\ELSIF{\(r<n_{\rm th}\)}
    \STATE Compute \([Q_{\rm out},R_{\rm post}]={\rm CholQR}(Q_{\rm pre})\) using \eqref{eq:cholqr-kernel}.
\ELSE
    \STATE Apply Algorithm~\ref{alg:cbgs} to consecutive column blocks of \(Q_{\rm pre}\):
    \(\,[Q_{\rm out},R_{\rm post}]={\rm CBGS}(Q_{\rm pre})\).
\ENDIF
\STATE Form \(R_{\rm out}=R_{\rm post}R_{\rm pre}\).
\RETURN \(Q_{\rm out},R_{\rm out}\)
\end{algorithmic}
\end{algorithm}

\subsection{Computational Cost}

Suppose that \(X\) has \(p\) blocks of width \(b\), so \(n=pb\), and that
all directions are retained. For an \(m\times b\) block, forming one
triangle of its Gram matrix costs \(mb^2\) flops to leading order.
SVQB then multiplies the block by the Gram eigenvector matrix at a cost
of \(2mb^2\) flops, while CholQR uses a triangular solve costing \(mb^2\)
flops. Including the factorization of the small Gram matrix gives
\begin{align}
\operatorname{flops}_{\rm SVQB}(m,b)
&=3mb^2+O(b^3+mb),\label{eq:flops-svqb}\\
\operatorname{flops}_{\rm CholQR}(m,b)
&=2mb^2+O(b^3+mb).\label{eq:flops-cholqr}
\end{align}

Projecting a block \(Y\) against a preceding basis block \(Q_j\) requires
two matrix products. Computing \(C=Q_j^\top Y\) and updating
\(Y\leftarrow Y-Q_jC\) each cost \(2mb^2\) flops to leading order.
In one CBGS sweep, block \(i\) undergoes \(i-1\) such projections
followed by one local CholQR. Summing over the blocks gives
\begin{equation}
\operatorname{flops}_{\rm CBGS}(m,n)
=\sum_{i=1}^p\left(4m(i-1)b^2+2mb^2\right)+O(pb^3+mn)
=2mn^2+O(pb^3+mn).
\label{eq:flops-cbgs}
\end{equation}

BSVQB-BMGS uses the same projections as CBGS and normalizes each block
with SVQB. BSVQB-BCGS2 projects twice against the preceding basis before
the SVQB step. Their leading preprocessing costs are
\[
\begin{aligned}
\text{BSVQB-BMGS:}\quad
&\sum_{i=1}^p\left(4m(i-1)b^2+3mb^2\right)
=\left(2+\frac1p\right)mn^2,\\
\text{BSVQB-BCGS2:}\quad
&\sum_{i=1}^p\left(8m(i-1)b^2+3mb^2\right)
=\left(4-\frac1p\right)mn^2.
\end{aligned}
\]
Global CholQR and one CBGS sweep each add \(2mn^2\) flops to leading
order. Including the \(O(n^3)\) cost of forming
\(R_{\rm out}=R_{\rm post}R_{\rm pre}\) gives
\begin{align}
\operatorname{flops}_{\rm BSCQR\text{-}BMGS}
&=\left(4+\frac1p\right)mn^2+O(n^3+pb^3+mn),
\label{eq:flops-bscqr-bmgs}\\
\operatorname{flops}_{\rm BSCQR\text{-}BCGS2}
&=\left(6-\frac1p\right)mn^2+O(n^3+pb^3+mn).
\label{eq:flops-bscqr-bcgs2}
\end{align}
With CBGS postprocessing, BSCQR-BMGS performs the same two sweeps of
block projections and updates as CBGS2 for a common partition. Replacing
CholQR by SVQB in the first sweep adds \(mnb\) flops to leading order,
a fraction \(1/(4p)\) of the \(4mn^2\) flops for CBGS2.

\section{Error Analysis of the BSCQR Algorithms}
\label{sec:stability-bscqr}

The orthogonality analysis first bounds the error in the intermediate
basis by $O(\bu\kappa^2)$, where $\kappa$ bounds the condition numbers of
the input blocks. Under the sufficient conditions below, this bound keeps
the intermediate basis well conditioned, and either postprocessing scheme
reduces the final orthogonality error to $O(\bu)$. The reconstruction
analysis follows the coefficients stored in both stages through the
matrix multiplication that forms the final factor.

\subsection{Assumptions and Local Error Estimates}

Let $X=[X_1,\ldots,X_p]\in\R^{m\times n}$, with $m\ge n=pb$ and
$X_i\in\R^{m\times b}$. The bounds below assume equal block widths and
no rank truncation. The implementation also accepts a shorter final block.
The local error due to discarded directions in exact arithmetic is given in
Remark~\ref{rem:truncation-error}.  Hats denote computed quantities,
$\norm{\cdot}$ is the spectral norm, and $\normF{\cdot}$ is the Frobenius norm.
We use the standard floating point model without overflow or underflow.

For the first $i$ blocks, collect the input columns and the computed basis
columns into two matrices and denote their orthogonal projectors by
\[
X^{(i)}=[X_1,\ldots,X_i],\qquad
\widehat Q^{(i)}=[\widehat Q_1,\ldots,\widehat Q_i],\qquad
P_i^X=P_{\range(X^{(i)})},\qquad
\widehat P_i^Q=P_{\range(\widehat Q^{(i)})},
\]
with $P_0^X=0$.  In particular, $\widehat P_i^Q$ is the exact projector onto
the computed space; it generally differs from
$\widehat Q^{(i)}(\widehat Q^{(i)})^\top $.

We assume that the input blocks satisfy
\begin{equation}
\cond(X_i)\le\kappa,\qquad i=1,\ldots,p,
\label{eq:block-cond}
\end{equation}
and, for any orthonormal basis $U_i^X$ of $\range(X_i)$,
\begin{equation}
\smin((I-P_{i-1}^X)U_i^X)\ge s_0>0,\qquad i=2,\ldots,p.
\label{eq:block-separation}
\end{equation}
Here $s_0\le1$ is independent of $\bu$ and $\kappa$. The first assumption
controls conditioning within each block. The second puts every unit vector
in the new block's column space at distance at least $s_0$ from the
preceding input space. We also require
\begin{equation}
\bu\kappa^2\le c_0,
\label{eq:smallness}
\end{equation}
where Theorem~\ref{thm:pre-orthogonality} gives explicit restrictions on
$c_0$. We impose the dimension conditions
\begin{equation}
mn\sqrt p\,\bu\le\frac1{64},\qquad
n(n+1)\bu\le\frac1{64}.
\label{eq:dimension-smallness}
\end{equation}
These imply
\begin{equation}
\gamma_j:=\frac{j\bu}{1-j\bu}\le1.1j\bu,
\qquad 1\le j\le\max\{m,n+1\}.
\label{eq:gamma-m-bound}
\end{equation}
In all $O(\bu)$ statements below, the dimensions, block partition,
separation parameter, and local kernel constants are held fixed.

\subsubsection{SVQB normalization}
\label{subsec:orth-svqb}

Let $A\in\R^{m\times b}$ have full column rank. We form its unscaled Gram
matrix $A^\top A$ and retain all computed eigenvalues in $\widehat\Lambda$.
By the backward error bound for the symmetric eigensolver, there is an
orthogonal eigenvector matrix $U$ of a perturbed Gram matrix such that
the computed eigenvectors satisfy $\widehat V=U+E_V$, with
$\norm{E_V}\le c_V\bu$ \cite[Sec.~4.7.1]{lapack-users-guide}. Write
\begin{equation}
\widehat Q=AU\widehat\Lambda^{-1/2}+\Delta,
\qquad
\widehat S=U\widehat\Lambda U^\top,\qquad U^\top U=I.
\label{eq:svqb-output}
\end{equation}
The errors in Gram formation and eigendecomposition together bound
$\norm{\widehat S-A^\top A}$ as in
\cite[eqs.~(4.1)--(4.3)]{stathopoulos2002block}.
For the eigenvector orthogonality bound, $UU^\top=I$ gives
$\norm{I-\widehat V\widehat V^\top}\le 2\norm{E_V}+\norm{E_V}^2$.
\begin{equation}
\norm{\widehat S-A^\top A}\le c_S\bu\norm A^2,\qquad
\norm{I-\widehat V\widehat V^\top}\le c_{\rm eig}\bu .
\label{eq:svqb-gram-pert}
\end{equation}
Fix $0<\eta<1/4$. If $c_S\bu\cond^2(A)\le\eta$, Weyl's inequality gives
$\lambda_{\min}(\widehat S)\ge(1-\eta)\smin^2(A)$. For
$Z=AU\widehat\Lambda^{-1/2}$ we then have
$\norm{Z^\top Z-I}\le\norm{\widehat S-A^\top A}/\lambda_{\min}(\widehat S)$.
Applying the argument of Stathopoulos and Wu
\cite[Theorem~4.1, eqs.~(4.9) and (4.11)--(4.13)]{stathopoulos2002block}
to this unscaled block gives
\begin{equation}
\norm\Delta\le c_\Delta\bu\cond(A),\qquad
\norm{\widehat Q^\top \widehat Q-I}\le c_Q\bu\cond^2(A).
\label{eq:svqb-orth-known}
\end{equation}
Here $\Delta$ includes $AE_V\widehat\Lambda^{-1/2}$, whose norm is
$O(\bu\cond(A))$ by the same eigenvalue bound.
The constants depend on the kernel and dimensions. Set
$c_{\rm svqb}=\max\{c_S,c_\Delta,c_Q\}$.

For the subspace bounds we use
\begin{equation}
\norm{(I-P_{\mathcal S})P_{\range(M)}}
\le\frac{\norm{(I-P_{\mathcal S})M}}{\smin(M)}
\label{eq:subspace-pert-basic}
\end{equation}
for a matrix $M$ of full column rank. This follows by substituting
$P_{\range(M)}=MM^\dagger$ and using $\norm{M^\dagger}=1/\smin(M)$.
If $\mathcal S$ and $\range(M)$ have the same dimension, the left side
equals their projector distance.

\begin{lemma}[Local SVQB estimates]
\label{lem:svqb-subspace}
\label{lem:svqb-reconstruction}
Let $A$ have full column rank. Suppose SVQB retains all computed Gram
eigenvalues and that
\begin{equation}
c_{\rm svqb}\bu\cond^2(A)\le\eta.
\label{eq:svqb-smallness}
\end{equation}
Then $\widehat S$ is positive definite, $\widehat Q$ has full column rank,
and
\begin{equation}
\norm{P_{\range(A)}-P_{\range(\widehat Q)}}
\le C_{\rm sub}\bu\cond(A),\qquad
C_{\rm sub}:=\frac{c_\Delta}{\sqrt{1-\eta}}.
\label{eq:svqb-subspace}
\end{equation}
For the factor $\widehat R_A=\operatorname{fl}
(\widehat\Lambda^{1/2}\widehat V^\top)$ formed in Algorithm~\ref{alg:svqb},
\begin{equation}
\normF{A-\widehat Q\widehat R_A}
\le c_R\bu\norm A,\qquad
c_R:=6b^2+1.1c_{\rm eig}\sqrt b .
\label{eq:svqb-rec-bound}
\end{equation}
\end{lemma}

\begin{proof}
Since $c_{\rm svqb}\ge\max\{c_S,c_Q\}$, \eqref{eq:svqb-smallness} gives
$\lambda_{\min}(\widehat S)\ge(1-\eta)\smin^2(A)>0$ and, by
\eqref{eq:svqb-orth-known}, $\smin(\widehat Q)\ge\sqrt{1-\eta}$. Since
$(I-P_{\range(A)})\widehat Q=(I-P_{\range(A)})\Delta$,
\eqref{eq:subspace-pert-basic} proves \eqref{eq:svqb-subspace}.

For reconstruction, let $\widehat D$ contain the computed square roots of
the eigenvalues.  Forming $\widehat T=\operatorname{fl}(A\widehat V)$ and scaling
the two factors gives
\[
\widehat T=A\widehat V+E_T,\qquad
\widehat Q\widehat D=\widehat T+E_D,\qquad
\widehat R_A=\widehat D\widehat V^\top+F_A.
\]
Write $v=\norm{\widehat V}$, so $v^2\le1+c_{\rm eig}\bu$.  The product bound gives
$\normF{E_T}\le\gamma_b\normF A\normF{\widehat V}\le1.1b^2v\bu\norm A$ and hence
$\normF{\widehat T}\le1.1\sqrt b\,v\norm A$.  The diagonal scalings give
\[
\normF{E_D}\le\gamma_3\normF{\widehat T}\le3.41\sqrt b\,v\bu\norm A,\qquad
\normF{F_A}\le\bu\norm{\widehat D}\normF{\widehat V} .
\]
Using $\norm{\widehat D}\le1.1\sqrt{1+\eta}\norm A$ and
$\norm{\widehat Q}\le\sqrt{1+\eta}$ in the identity
\[
A-\widehat Q\widehat R_A
=A(I-\widehat V\widehat V^\top)-(E_T+E_D)\widehat V^\top-\widehat QF_A
\]
bounds the residual by
$[c_{\rm eig}\sqrt b+6b^2(1+c_{\rm eig}\bu)]\bu\norm A$,
since $\max\{v,v^2\}\le1+c_{\rm eig}\bu$ and $\eta<1/4$.
Now $b^2\bu\le1/64$ gives \eqref{eq:svqb-rec-bound}.
\end{proof}

\subsubsection{A computed projection update}

The same block update enters the two error estimates in different ways.
For orthogonality we compare the computed update with \((I-QQ^\top)V\).
For reconstruction we compare it with \(V-Q\widehat C\), since the
computed coefficients \(\widehat C\) are the ones stored in the factor.

\begin{lemma}[Two forms of the projection error]
\label{lem:projection-update}
Let $V\in\R^{m\times b}$ and $Q\in\R^{m\times kb}$, where
$1\le k\le p-1$ and $\norm Q\le1.1$.  Under
\eqref{eq:dimension-smallness}, form
\[
\widehat C=\operatorname{fl}(Q^\top V),\qquad
\widehat T=\operatorname{fl}(Q\widehat C),\qquad
\widehat W=\operatorname{fl}(V-\widehat T).
\]
Then $\normF{\widehat C}\le1.2\sqrt b\,\norm V$, and
\begin{align}
\widehat W&=(I-QQ^\top )V+E,
&\norm E&\le4.81b\sqrt k\,\gamma_m\norm V,
\label{eq:projection-update-orth}\\
\widehat W&=V-Q\widehat C+D,
&\normF D&\le3.2mb\sqrt k\,\bu\norm V.
\label{eq:projection-update-rec}
\end{align}
\end{lemma}

\begin{proof}
Let $\Delta C=\widehat C-Q^\top V$ and $\Delta T=\widehat T-Q\widehat C$.
The matrix product bounds in \cite{higham2002accuracy}, with inner dimensions
enlarged to $m$, imply
\[
\normF{\Delta C}\le1.1b\sqrt k\,\gamma_m\norm V,\qquad
\normF{\widehat C}\le1.1\sqrt b\,(1+\gamma_m\sqrt{kb})\norm V
\le1.2\sqrt b\,\norm V.
\]
We used $\normF Q\le1.1\sqrt{kb}$ and
$\gamma_m\sqrt{kb}\le1/64$, which follows from
\eqref{eq:dimension-smallness}.  A second multiplication and the subtraction
give
\[
\normF{\Delta T}\le1.32b\sqrt k\,\gamma_m\norm V,\qquad
\normF{\widehat T}\le1.35\sqrt b\,\norm V,
\]
and hence
\[
\normF D\le(1.32b\sqrt k\,\gamma_m+2.35\sqrt b\,\bu)\norm V.
\]
Since $m\ge pb\ge2b$, we obtain $\normF D\le
3.2mb\sqrt k\,\bu\norm V$.  Finally $E=D-Q\Delta C$, so
\[
\norm E\le(2.53b\sqrt k\,\gamma_m+2.35\sqrt b\,\bu)\norm V
\le4.81b\sqrt k\,\gamma_m\norm V,
\]
where $\gamma_m\ge m\bu$ and $m\sqrt{bk}\ge2$ suffice for the last bound.
\end{proof}

\subsection{Orthogonality Error Analysis}

\subsubsection{Extending a computed prefix}

When a new block is appended, we must control both its orthogonality to
the preceding basis and the change in the subspace spanned by the
computed columns. The following estimates serve both preprocessing
variants and CBGS postprocessing. Let
$W_i=(I-P_{i-1}^X)X_i$ and choose a nonsingular $B_i$ such that
$U_i^W=W_iB_i$ has orthonormal columns, for example from a thin SVD of $W_i$.
The separation assumption gives
\begin{equation}
\norm{B_i}\le\frac1{s_0\smin(X_i)},\qquad
\norm{X_iB_i}\le\frac1{s_0}.
\label{eq:Bw-and-XBw}
\end{equation}
Indeed, $\norm{(I-P_{i-1}^X)y}\ge s_0\norm y$ for $y\in\range(X_i)$.
Taking $y=X_iB_i z$ and using $\norm{W_iB_i z}=\norm z$ gives
$\norm z\ge s_0\norm{X_iB_i z}\ge s_0\smin(X_i)\norm{B_i z}$.
The bound on $\norm{X_iB_i}$ lets us estimate a projection perturbation without
introducing an additional factor of $\kappa$.

\begin{lemma}[Prefix extension]
\label{lem:prefix-extension}
Let $S$ and $U$ have orthonormal columns with $S^\top U=0$.  Suppose that $Q$ and
$q$ have the same numbers of columns as $S$ and $U$, respectively, and
\[
\norm{Q^\top Q-I}\le g,\quad \norm{q^\top q-I}\le d,\quad
\norm{P_{\range(Q)}-SS^\top }\le s,\quad
\norm{P_{\range(q)}-UU^\top }\le t.
\]
If $g,d\le0.1$ and $\frac{11}{9}\sqrt{s^2+t^2}\le0.1$, then
\begin{align}
\norm{Q^\top q}&\le1.21(s+t),
\label{eq:prefix-cross-update}\\
\norm{[Q,q]^\top [Q,q]-I}&\le\max\{g,d\}+1.21(s+t),
\label{eq:prefix-gram-update}\\
\norm{P_{\range([Q,q])}-P_{\range([S,U])}}
&\le\frac{11}{9}\sqrt{s^2+t^2}.
\label{eq:prefix-space-update}
\end{align}
\end{lemma}

\begin{proof}
Since $\norm Q,\norm q\le1.1$, splitting
$Q^\top q=Q^\top SS^\top q+Q^\top (I-SS^\top )q$ gives
\eqref{eq:prefix-cross-update}: the two terms are bounded by $1.21t$ and
$1.21s$.  The Gram defect $[Q,q]^\top[Q,q]-I$ has diagonal blocks $Q^\top Q-I$, $q^\top q-I$ and
off-diagonal block $Q^\top q$, so its norm is at most
$\max\{g,d\}+\norm{Q^\top q}$.

For the subspace estimate, align orthonormal bases $T,V$ of $\range(Q)$ and
$\range(q)$ with $S,U$, respectively. For equal dimensional subspaces
with projector distance $h\le0.1$, the SVD of the matrix of inner products
between their orthonormal bases gives aligned bases whose difference has spectral norm
$\sqrt{2-2\sqrt{1-h^2}}\le1.1h$.  Therefore
\[
\norm{[T,V]-[S,U]}\le1.1\sqrt{s^2+t^2}\le0.1,
\qquad \smin([T,V])\ge0.9.
\]
The ranges of $[T,V]$ and $[Q,q]$ agree.  Applying
\eqref{eq:subspace-pert-basic} to $[T,V]$ proves
\eqref{eq:prefix-space-update}.
\end{proof}

\subsubsection{BSVQB preprocessing}

We give one theorem for both variants, with separate estimates for their
projection operators.  Write $\nu={\rm C}$ for BSVQB-BCGS2 and $\nu={\rm M}$
for BSVQB-BMGS.  Define
\begin{align}
\alpha_{\rm C}&=2.21+\frac{121}{81s_0},
\label{eq:alpha-C}\\
\alpha_{\rm M}&=\frac12\left[
3.21+\frac{220}{81s_0}
+\sqrt{\left(3.21+\frac{220}{81s_0}\right)^2-8.84}\right],
& r_{\rm M}&=\frac{\alpha_{\rm M}}{\alpha_{\rm M}-1}.
\label{eq:alpha-M}
\end{align}
The following constants bound the conditioning of the projected block
($d_\nu$), roundoff in the projection ($h_\nu$), and the resulting
subspace error ($t_\nu$ and $v_\nu$).
\begin{center}
\renewcommand{\arraystretch}{1.6}
\begin{tabular}{ccccc}
\toprule
$\nu$ & $d_\nu$ & $h_\nu$ & $t_\nu$ & $v_\nu$\\
\midrule
$\rm C$ & $\dfrac{4}{3s_0}$ & $\dfrac{11.1mn}{\kappa\sqrt p}$
& $\dfrac{11}{9s_0}$ & $\dfrac{22}{9s_0}$\\[3pt]
$\rm M$ & $\dfrac{11}{9s_0}$ & $\dfrac{5.9mn}{\kappa}$
& $\dfrac{20r_{\rm M}}{9s_0}$ & $\dfrac{7}{3s_0}$\\[3pt]
\bottomrule
\end{tabular}
\end{center}
Set
\begin{equation}
\theta_\nu=c_0\max\left\{c_Q,\frac{C_{\rm sub}}\kappa,h_\nu\right\},
\qquad
\beta_\nu=d_\nu^2-1+1.21v_\nu,\qquad
a_1^\nu=1,\quad a_{i+1}^\nu=\alpha_\nu a_i^\nu+\beta_\nu.
\label{eq:pre-recursion}
\end{equation}
Both choices satisfy $\alpha_\nu=2.21+\frac{11}{9}t_\nu$.
For BMGS this follows by substituting $r_{\rm M}$ into the quadratic
equation defining $\alpha_{\rm M}$.

\begin{theorem}[Orthogonality of the preprocessing stage]
\label{thm:pre-orthogonality}
Under \eqref{eq:block-cond}--\eqref{eq:dimension-smallness} and the local
SVQB model \eqref{eq:svqb-output}--\eqref{eq:svqb-orth-known}, assume for
the chosen variant $\nu$ that
\begin{equation}
a_p^\nu\theta_\nu\le0.1.
\label{eq:pre-stability-conditions}
\end{equation}
Suppose also that each SVQB call satisfies the local stability condition
\eqref{eq:svqb-smallness}.  A sufficient uniform condition is
$c_{\rm svqb}d_\nu^2c_0\le\eta$.
Then every computed prefix has full column rank and satisfies
\begin{align}
\norm{(\widehat Q^{(i)})^\top \widehat Q^{(i)}-I}
&\le G_i^\nu\bu\kappa^2\le0.1,
\label{eq:pre-prefix-gram}\\
\norm{P_i^X-\widehat P_i^Q}
&\le S_i^\nu\bu\kappa^2\le0.1.
\label{eq:pre-prefix-subspace}
\end{align}
Each constant admits an upper bound of the form $A+B/\kappa$, where $A,B$
depend only on the fixed dimensions, $s_0$, and the SVQB constants.
In particular, for $\widehat Q_{\rm pre}=\widehat Q^{(p)}$,
\begin{equation}
\norm{\widehat Q_{\rm pre}^\top \widehat Q_{\rm pre}-I}
\le C_{\rm pre}\bu\kappa^2\le0.1,
\qquad C_{\rm pre}:=G_p^\nu.
\label{eq:pre-global-orth}
\end{equation}
The same prefix Gram bound controls each diagonal block
$\widehat Q_j^\top \widehat Q_j-I$ and cross block
$\widehat Q_j^\top \widehat Q_k$, $j<k\le i$.
\end{theorem}

\begin{proof}
Set $\varepsilon=\bu\kappa^2$.  Besides $G_i^\nu,S_i^\nu$, track constants
$D_i^\nu,N_i^\nu$ such that
\[
\norm{\widehat Q_i^\top \widehat Q_i-I}\le D_i^\nu\varepsilon,
\qquad
\norm{P_{\range(\widehat Q_i)}-P_{\range(U_i^W)}}
\le N_i^\nu\varepsilon.
\]
We prove simultaneously that
\begin{equation}
c_0\max\{G_i^\nu,S_i^\nu,D_i^\nu,N_i^\nu\}
\le a_i^\nu\theta_\nu\le0.1.
\label{eq:pre-scaled-induction}
\end{equation}
For $i=1$, Lemma~\ref{lem:svqb-subspace} gives
$G_1^\nu=D_1^\nu=c_Q$ and
$S_1^\nu=N_1^\nu=C_{\rm sub}/\kappa$, so the assertion follows from
the definition of $\theta_\nu$.

Assume the bounds hold through block $i$.  Then
$\norm{\widehat Q^{(i)}},\norm{\widehat Q_j}\le1.1$ for $j\le i$.
We first estimate the projected block $\widehat A_{i+1}$ for each variant.

\emph{BCGS2 projection.}
Write $Q=\widehat Q^{(i)}$, $P=P_{\range(Q)}$, and $F=P-QQ^\top$.
A thin SVD gives $\norm F=\norm{Q^\top Q-I}\le G_i^{\rm C}\varepsilon$.
Since $(I-P)F=F(I-P)=0$, the two projection steps satisfy
\begin{equation}
\widehat H_i:=I-QQ^\top=(I-P)+F,\qquad
\widehat H_i^2=(I-P)+F^2 .
\label{eq:Hhat-close}
\end{equation}
It follows that $\norm{\widehat H_i}\le1$ and, as $G_i^{\rm C}\varepsilon\le0.1$,
\begin{equation}
\norm{\widehat H_i^2-(I-P_i^X)}
\le S_i^{\rm C}\varepsilon+(G_i^{\rm C}\varepsilon)^2
\le (S_i^{\rm C}+0.1G_i^{\rm C})\varepsilon .
\label{eq:Hhat2-close}
\end{equation}
The two computed updates have the form
\[
\widehat Y_{i+1}=\widehat H_iX_{i+1}+E_1,\qquad
\widehat A_{i+1}=\widehat Z_{i+1}
=\widehat H_i^2X_{i+1}+\widehat H_iE_1+E_2.
\]
Lemma~\ref{lem:projection-update} and the dimension conditions yield
\begin{equation}
\begin{gathered}
\norm{E_1}\le5.3mb\sqrt i\,\bu\norm{X_{i+1}},\qquad
\norm{E_2}\le5.8mb\sqrt i\,\bu\norm{X_{i+1}},\\
\norm{\widehat Y_{i+1}}\le1.09\norm{X_{i+1}},\qquad
\norm{\widehat A_{i+1}}\le1.19\norm{X_{i+1}}.
\end{gathered}
\label{eq:BCGS2-projection-bounds}
\end{equation}
Each update increases the input norm by a factor of at most
$1+4.81b\sqrt i\,\gamma_m\le1.09$.

Multiplying the expression for $\widehat A_{i+1}$ by $B_{i+1}$ and using
\eqref{eq:Bw-and-XBw} gives
\begin{equation}
\norm{\widehat A_{i+1}B_{i+1}-U_{i+1}^W}
\le M_{i+1}^{\rm C}\varepsilon,\qquad
M_{i+1}^{\rm C}:=\frac1{s_0}
\left(S_i^{\rm C}+0.1G_i^{\rm C}+\frac{11.1mb\sqrt i}{\kappa}\right).
\label{eq:BCGS2-normalized-residual}
\end{equation}
Here $11.1=5.3+5.8$, and $\norm{X_{i+1}}\norm{B_{i+1}}\le\kappa/s_0$. Thus
\begin{equation}
M_{i+1}^{\rm C}c_0
\le\frac{1.1a_i^{\rm C}+1}{s_0}\theta_{\rm C}
\le a_{i+1}^{\rm C}\theta_{\rm C}\le0.1.
\label{eq:BCGS2-M-small}
\end{equation}

\emph{BMGS projection.}
Now put
\[
\widehat{\mathcal H}_i
=(I-\widehat Q_i\widehat Q_i^\top )\cdots(I-\widehat Q_1\widehat Q_1^\top ),
\qquad
\widehat A_{i+1}=\widehat Y_{i+1}
=\widehat{\mathcal H}_iX_{i+1}+E.
\]
Each factor in $\widehat{\mathcal H}_i$ has norm at most one, because
$\norm{\widehat Q_j^\top \widehat Q_j-I}\le0.1$.
Lemma~\ref{lem:projection-update}, applied successively, gives for every
intermediate block
\begin{equation}
\norm{\widehat Y_{i+1}^{(j)}}
\le(1+4.81b\gamma_m)^j\norm{X_{i+1}}
\le1.1\norm{X_{i+1}},\qquad
\norm E\le5.9mbi\,\bu\norm{X_{i+1}}.
\label{eq:BMGS-projection-bounds}
\end{equation}
The bound on $\norm E$ sums the local errors through products of norm at
most one. The intermediate norm bound follows from
$4.81bi\gamma_m\le5.291mn\bu\le5.291/64$.

To compare the product with the exact complementary projector, set
$\mathcal E_i=\widehat{\mathcal H}_i-(I-P_i^X)$ and
$P_i^W=P_{\range(U_i^W)}$.  The identity
$P_i^X=P_{i-1}^X+P_i^W$ gives
\[
\mathcal E_i=(I-\widehat Q_i\widehat Q_i^\top )\mathcal E_{i-1}
+(P_i^W-\widehat Q_i\widehat Q_i^\top )(I-P_{i-1}^X).
\]
The second term is bounded by $(N_i^{\rm M}+D_i^{\rm M})\varepsilon$.
Starting from $\mathcal E_0=0$, we obtain
\begin{equation}
\norm{\widehat{\mathcal H}_i-(I-P_i^X)}\le L_i^{\rm M}\varepsilon,
\qquad L_i^{\rm M}:=\sum_{j=1}^i(N_j^{\rm M}+D_j^{\rm M}),\qquad
L_i^{\rm M}c_0\le2r_{\rm M}a_i^{\rm M}\theta_{\rm M}.
\label{eq:BMGS-H-close}
\end{equation}
Here $\sum_{j=1}^i a_j^{\rm M}\le r_{\rm M}a_i^{\rm M}$ follows from
$a_{j+1}^{\rm M}\ge\alpha_{\rm M}a_j^{\rm M}$.
Combining the projection error in \eqref{eq:BMGS-projection-bounds},
the projector bound \eqref{eq:BMGS-H-close}, and \eqref{eq:Bw-and-XBw} gives
\begin{equation}
\norm{\widehat A_{i+1}B_{i+1}-U_{i+1}^W}
\le M_{i+1}^{\rm M}\varepsilon,\qquad
M_{i+1}^{\rm M}:=\frac1{s_0}
\left(L_i^{\rm M}+\frac{5.9mbi}{\kappa}\right),
\label{eq:BMGS-normalized-residual}
\end{equation}
where
\begin{equation}
M_{i+1}^{\rm M}c_0
\le\frac{2r_{\rm M}a_i^{\rm M}+1}{s_0}\theta_{\rm M}
\le a_{i+1}^{\rm M}\theta_{\rm M}\le0.1.
\label{eq:BMGS-M-small}
\end{equation}

\emph{Normalization and the common induction step.}
For either variant, the preceding estimates imply
\[
\smin(\widehat A_{i+1}B_{i+1})\ge0.9,\qquad
\smin(\widehat A_{i+1})\ge0.9s_0\smin(X_{i+1}),\qquad
\cond(\widehat A_{i+1})\le d_\nu\kappa.
\]
The assumed local stability condition permits the use of
Lemma~\ref{lem:svqb-subspace}.  The stated uniform condition is sufficient
because $\cond(\widehat A_{i+1})\le d_\nu\kappa$ and
$\bu\kappa^2\le c_0$; it also covers the first block since $d_\nu\ge1$.
We may take
\begin{equation}
D_{i+1}^\nu=c_Qd_\nu^2,\qquad
N_{i+1}^\nu=\frac{10}{9}M_{i+1}^\nu
+\frac{d_\nu C_{\rm sub}}\kappa.
\label{eq:pre-local-constants}
\end{equation}
The first term in $N_{i+1}^\nu$ follows from
\eqref{eq:subspace-pert-basic} applied to $\widehat A_{i+1}B_{i+1}$;
the second is the subspace perturbation caused by SVQB.  The two projection
estimates now give the common bounds
\begin{equation}
D_{i+1}^\nu c_0\le d_\nu^2\theta_\nu,\qquad
N_{i+1}^\nu c_0\le(t_\nu a_i^\nu+v_\nu)\theta_\nu.
\label{eq:pre-local-scaled}
\end{equation}

Define
\begin{equation}
\begin{split}
K_{i+1}^\nu&=1.21(S_i^\nu+N_{i+1}^\nu),\\
G_{i+1}^\nu&=\max\{G_i^\nu,D_{i+1}^\nu\}+K_{i+1}^\nu,\qquad
S_{i+1}^\nu=\frac{11}{9}
\sqrt{(S_i^\nu)^2+(N_{i+1}^\nu)^2}.
\end{split}
\label{eq:pre-prefix-recursions}
\end{equation}
We verify their size before applying Lemma~\ref{lem:prefix-extension}.
Since $a_i^\nu,d_\nu^2\ge1$, the parameter definitions give
\begin{align*}
G_{i+1}^\nu c_0
&\le\bigl([2.21+1.21t_\nu]a_i^\nu
+d_\nu^2-1+1.21v_\nu\bigr)\theta_\nu
\le a_{i+1}^\nu\theta_\nu,\\
S_{i+1}^\nu c_0
&\le\frac{11}{9}
\bigl(\sqrt{1+t_\nu^2}\,a_i^\nu+v_\nu\bigr)\theta_\nu
\le a_{i+1}^\nu\theta_\nu.
\end{align*}
For the last inequalities, use
$\alpha_\nu=2.21+\frac{11}{9}t_\nu
\ge\max\{2.21+1.21t_\nu,\frac{11}{9}\sqrt{1+t_\nu^2}\}$
and $\beta_\nu\ge\frac{11}{9}v_\nu$, valid for $0<s_0\le1$.
These bounds also control $D_{i+1}^\nu$ and $N_{i+1}^\nu$.
All hypotheses of Lemma~\ref{lem:prefix-extension} therefore hold with
$S$ a basis of $\range(X^{(i)})$ and $U=U_{i+1}^W$.
It proves the prefix estimates and closes \eqref{eq:pre-scaled-induction}.

Finally, the recursions involve sums, maxima, and Euclidean norms of
nonnegative constants whose initial terms have bounds of the form
$A+B/\kappa$.  Using $\sqrt{x^2+y^2}\le x+y$ preserves this form at each
step.  This proves the stated dependence of the constants.
\end{proof}

\begin{remark}[Dependence on the block partition]
\label{rem:orth-recursion-constants}
The recurrence that bounds error growth across blocks has the explicit solution
\[
a_p^\nu=\alpha_\nu^{p-1}
+\beta_\nu\frac{\alpha_\nu^{p-1}-1}{\alpha_\nu-1}.
\]
Thus the sufficient condition $a_p^\nu\theta_\nu\le0.1$ can become
restrictive as $p$ increases or $s_0$ decreases. At each extension the
induction adds upper bounds for the preceding subspace error and the new
projection error. This allows the two errors to reinforce one another at
every block. Projection roundoff enters $\theta_\nu$ through
$mb\sqrt p$ for BCGS2 and $mbp$ for BMGS.
\end{remark}

\subsubsection{CholQR and CBGS postprocessing}

The preprocessing estimate \eqref{eq:pre-global-orth} gives
\begin{equation}
\norm{\widehat Q_{\rm pre}}\le\sqrt{1.1},\qquad
\smin(\widehat Q_{\rm pre})\ge\sqrt{0.9},\qquad
\cond(\widehat Q_{\rm pre})\le\kappa_{\rm pre}:=\sqrt{\frac{1.1}{0.9}}.
\label{eq:Qpre-basic-bounds}
\end{equation}
For an $m\times\ell$ input $A$ with $\ell\le n$, the CholQR analysis in
\cite[(2.1), Lemma~3.1, and (3.24)]{yamamoto2015roundoff} uses
\begin{equation}
\delta_\ell(A)=8\cond(A)\sqrt{m\ell\bu+\ell(\ell+1)\bu}.
\label{eq:cholqr-delta}
\end{equation}
Under \eqref{eq:dimension-smallness}, $\delta_\ell(A)\le1$ guarantees
successful factorization and the bounds
\begin{equation}
\norm{\widehat Q^\top \widehat Q-I}\le\frac5{64}\delta_\ell(A)^2,
\qquad
\normF{A-\widehat Q\widehat R}
\le1.4\ell^2\cond(A)\bu\norm A.
\label{eq:cholqr-local-estimates}
\end{equation}

\begin{theorem}[CholQR postprocessing]
\label{thm:BSCQR-chol-stability}
Assume the hypotheses of Theorem~\ref{thm:pre-orthogonality} for the chosen preprocessing
variant.  If $(m+n+1)n\bu\le9/704$, global CholQR postprocessing gives
\begin{equation}
\norm{\widehat Q_{\rm out}^\top \widehat Q_{\rm out}-I}
\le\frac{55}{9}(m+n+1)n\bu.
\label{eq:BSCQR-chol-final-orth}
\end{equation}
\end{theorem}

\begin{proof}
By \eqref{eq:Qpre-basic-bounds},
$\delta_n(\widehat Q_{\rm pre})^2
\le\frac{704}{9}(m+n+1)n\bu\le1$.
The result follows from \eqref{eq:cholqr-local-estimates}.
\end{proof}

For CBGS, the input blocks inherit uniform conditioning and separation from
\eqref{eq:Qpre-basic-bounds}.  To bound the separation, write
$P_{i-1}^{\rm pre}=P_{\range(\widehat Q_{\rm pre}^{(i-1)})}$.  For every
$y\in\R^b$,
\[
\norm{(I-P_{i-1}^{\rm pre})\widehat Q_i^{\rm pre}y}
=\min_z\norm{\widehat Q_{\rm pre}^{(i)}[-z^\top ,y^\top ]^\top }
\ge\sqrt{0.9}\norm y.
\]
Since $\norm{\widehat Q_i^{\rm pre}}\le\sqrt{1.1}$, an orthonormal basis
$U_i^{\rm pre}$ of this block satisfies
\begin{equation}
\cond(\widehat Q_i^{\rm pre})\le\kappa_{\rm pre},\qquad
\smin((I-P_{i-1}^{\rm pre})U_i^{\rm pre})
\ge s_{\rm pre}:=\sqrt{\frac{0.9}{1.1}}.
\label{eq:Qpre-block-separation}
\end{equation}
The BMGS projection argument then bounds the condition number of each
local CholQR input by
\begin{equation}
\mu_{\rm post}:=\frac{11\kappa_{\rm pre}}{9s_{\rm pre}}
=\frac{121}{81}.
\label{eq:mu-post-def}
\end{equation}
This bound will be verified within the induction below.

Suppose
\begin{equation}
\delta_b:=8\mu_{\rm post}\sqrt{mb\bu+b(b+1)\bu}\le1.
\label{eq:local-chol-delta-small}
\end{equation}
For a local input $Y$ with $\cond(Y)\le\mu_{\rm post}$,
\eqref{eq:cholqr-local-estimates} implies
\begin{equation}
\norm{\widehat Q^\top \widehat Q-I}\le c_Q^{\rm chol}\bu,
\qquad
c_Q^{\rm chol}:=5\mu_{\rm post}^2(m+b+1)b.
\label{eq:local-chol-orth}
\end{equation}
For the local reconstruction residual $F=Y-\widehat Q\widehat R$,
\eqref{eq:cholqr-local-estimates} gives
\[
\norm F\le\normF F\le1.4b^2\mu_{\rm post}\bu\norm Y
\le1.4b^2\mu_{\rm post}^2\bu\smin(Y)\le0.1\smin(Y).
\]
The last inequality follows from \eqref{eq:dimension-smallness}.
Thus $\smin(\widehat Q\widehat R)\ge0.9\smin(Y)$, and
\eqref{eq:subspace-pert-basic} applied to $Y-F=\widehat Q\widehat R$ yields
\begin{equation}
\norm{P_{\range(Y)}-P_{\range(\widehat Q)}}
\le C_{\rm sub}^{\rm chol}\bu,
\qquad C_{\rm sub}^{\rm chol}:=\frac{14}{9}b^2\mu_{\rm post}^2.
\label{eq:local-chol-sub}
\end{equation}

Let $\alpha_{\rm post},\beta_{\rm post},r_{\rm post},a_i^{\rm post}$ be the
BMGS parameters and recurrence in \eqref{eq:alpha-M}--\eqref{eq:pre-recursion}
evaluated at $s_0=s_{\rm pre}$.  Set
\begin{equation}
\theta_{\rm post}=\bu\max\{c_Q^{\rm chol},C_{\rm sub}^{\rm chol},5.9mn\}.
\label{eq:theta-post}
\end{equation}

\begin{theorem}[CBGS postprocessing]
\label{thm:BSCQR-cbgs-stability}
Assume the hypotheses of Theorem~\ref{thm:pre-orthogonality} for the chosen preprocessing
variant, the local CholQR condition \eqref{eq:local-chol-delta-small}, and
\begin{equation}
a_p^{\rm post}\theta_{\rm post}\le0.1.
\label{eq:theta-post-small}
\end{equation}
Then one CBGS sweep gives
\begin{equation}
\norm{\widehat Q_{\rm out}^\top \widehat Q_{\rm out}-I}
\le C_{\rm CBGS}^{\rm post}\bu\le0.1,
\label{eq:BSCQR-cbgs-final-orth}
\end{equation}
where $C_{\rm CBGS}^{\rm post}$ is independent of $\bu$ and the original
block condition bound $\kappa$.
\end{theorem}

\begin{proof}
Use the BMGS induction with error scale $\bu$, input conditioning
$\kappa_{\rm pre}$, and separation $s_{\rm pre}$.  Denote its constants by
$G_i,S_i,D_i,N_i$.  The first block satisfies
$G_1=D_1=c_Q^{\rm chol}$ and
$S_1=N_1=C_{\rm sub}^{\rm chol}$.

Suppose $\bu\max\{G_j,S_j,D_j,N_j\}\le
a_j^{\rm post}\theta_{\rm post}$ for $j\le i$.
The product estimate \eqref{eq:BMGS-H-close} holds with
$L_i=\sum_{j=1}^i(N_j+D_j)$ and
$\bu L_i\le2r_{\rm post}a_i^{\rm post}\theta_{\rm post}$.
The normalized residual estimate becomes
\[
M_{i+1}=\frac{L_i+5.9mbi\kappa_{\rm pre}}{s_{\rm pre}},\qquad
\bu M_{i+1}
\le\frac{2r_{\rm post}a_i^{\rm post}+\kappa_{\rm pre}}{s_{\rm pre}}
\theta_{\rm post}
\le a_{i+1}^{\rm post}\theta_{\rm post}\le0.1.
\]
As in the preprocessing proof, the intermediate block has norm at most
$1.1$ times its input norm and minimum singular value at least
$0.9s_{\rm pre}$ times that of the input.  Its condition number is therefore
at most $\mu_{\rm post}$, justifying the local CholQR estimates.
They give
\[
D_{i+1}=c_Q^{\rm chol},\qquad
N_{i+1}=\frac{10}{9}M_{i+1}+C_{\rm sub}^{\rm chol}.
\]
In particular, since $10\kappa_{\rm pre}/9+s_{\rm pre}\le7/3$,
\[
\bu N_{i+1}\le
\left(\frac{20r_{\rm post}}{9s_{\rm pre}}a_i^{\rm post}
+\frac7{3s_{\rm pre}}\right)\theta_{\rm post}.
\]
Also $\bu D_{i+1}\le\theta_{\rm post}
\le(11/(9s_{\rm pre}))^2\theta_{\rm post}$.
These are precisely the bounds needed in \eqref{eq:pre-local-scaled}.
The common updates \eqref{eq:pre-prefix-recursions} and
Lemma~\ref{lem:prefix-extension} close the induction with
$C_{\rm CBGS}^{\rm post}=G_p$.
\end{proof}

\subsection{Reconstruction Error Analysis}
\label{subsec:reconstruction-bscqr}

To bound $X-\widehat Q_{\rm out}\widehat R_{\rm out}$ we need the
coefficients that enter $\widehat R_{\rm pre}$. For BSCQR-BCGS2 these
include the rounded sum of the coefficients from its two projections.
The residual form of Lemma~\ref{lem:projection-update} lets us follow
these stored quantities through assembly of the final factor.

\subsubsection{Assembly of the preprocessing factor}

\begin{lemma}[Residual of the projection stage]
\label{lem:projection-reconstruction}
Under the hypotheses of Theorem~\ref{thm:pre-orthogonality}, let $\widehat A_i$ be the input
to the $i$th SVQB call and let $\widehat R_{1:i-1,i}^{\rm pre}$ contain the
computed projection coefficients.  Then
\begin{equation}
\widehat A_i
=X_i-\widehat Q^{(i-1)}\widehat R_{1:i-1,i}^{\rm pre}+F_i^{\rm proj},
\qquad
\normF{F_i^{\rm proj}}\le\rho_i\bu\norm{X_i},
\label{eq:proj-rec-form}
\end{equation}
where the projection term is empty for $i=1$ and
\begin{equation}
\rho_1=0,\qquad
\rho_i=mb\max\{8.2\sqrt{i-1},\,3.6(i-1)\},\quad i\ge2.
\label{eq:rho-unified-def}
\end{equation}
\end{lemma}

\begin{proof}
For BCGS2, write $Q=\widehat Q^{(i-1)}$ and denote the two computed
coefficient matrices by $\widehat C^{(1)},\widehat C^{(2)}$.
Lemma~\ref{lem:projection-update} gives
\[
\widehat Y_i=X_i-Q\widehat C^{(1)}+D^{(1)},\qquad
\widehat A_i=\widehat Y_i-Q\widehat C^{(2)}+D^{(2)}.
\]
The stored sum is
$\widehat R_{1:i-1,i}^{\rm pre}
=\widehat C^{(1)}+\widehat C^{(2)}+\Delta C$.
Therefore
\[
F_i^{\rm proj}=D^{(1)}+D^{(2)}+Q\Delta C.
\]
Using $\norm{\widehat Y_i}\le1.09\norm{X_i}$ and the coefficient bound
in Lemma~\ref{lem:projection-update}, we obtain
\begin{align*}
&\normF{D^{(1)}}+\normF{D^{(2)}}
\le3.2(1+1.09)mb\sqrt{i-1}\,\bu\norm{X_i},\\
&\normF{Q\Delta C}
\le1.1\bu\left(\normF{\widehat C^{(1)}}+\normF{\widehat C^{(2)}}\right)
\le3\sqrt b\,\bu\norm{X_i}
\le1.5mb\sqrt{i-1}\,\bu\norm{X_i}.
\end{align*}
Adding the three error terms gives
$\normF{F_i^{\rm proj}}\le8.2mb\sqrt{i-1}\,\bu\norm{X_i}$.

For BMGS, summing the computed updates
\[
\widehat Y_i^{(j)}
=\widehat Y_i^{(j-1)}-\widehat Q_j\widehat C_{ji}+D_{ji},
\qquad j=1,\ldots,i-1,
\]
gives $F_i^{\rm proj}=\sum_{j=1}^{i-1}D_{ji}$.
By \eqref{eq:BMGS-projection-bounds}, each intermediate block has norm
at most $1.1\norm{X_i}$.  Applying \eqref{eq:projection-update-rec}
with $k=1$ therefore gives
\[
\normF{F_i^{\rm proj}}
\le3.2\cdot1.1\,mb(i-1)\bu\norm{X_i}
\le3.6mb(i-1)\bu\norm{X_i}.
\]
For $i=1$, $\widehat A_1=X_1$ and $F_1^{\rm proj}=0$.
\end{proof}

The projection bounds also give
$\norm{\widehat A_i}\le\theta_i\norm{X_i}$, where
$\theta_1=1$ and $\theta_i=1.19$ for $i\ge2$.
With $c_R$ from \eqref{eq:svqb-rec-bound}, define
\begin{equation}
\psi_i=\rho_i+c_R\theta_i,\qquad
\Psi=\left(\sum_{i=1}^p\psi_i^2\right)^{1/2}.
\label{eq:Psi-unified-def}
\end{equation}

\begin{theorem}[Preprocessing reconstruction error]
\label{thm:pre-reconstruction}
Under the hypotheses of Theorem~\ref{thm:pre-orthogonality}, let the off-diagonal blocks of
$\widehat R_{\rm pre}$ be the computed projection coefficients and the
diagonal blocks be the factors $\widehat R_{ii}^{\rm pre}$ returned by SVQB.
Then
\begin{equation}
X=\widehat Q_{\rm pre}\widehat R_{\rm pre}+E_{\rm pre},
\qquad \normF{E_{\rm pre}}\le\Psi\bu\norm X.
\label{eq:pre-rec-unified}
\end{equation}
\end{theorem}

\begin{proof}
The $i$th block column of the residual is
$E_i=\widehat A_i-\widehat Q_i\widehat R_{ii}^{\rm pre}-F_i^{\rm proj}$.
Lemmas~\ref{lem:svqb-reconstruction} and
\ref{lem:projection-reconstruction} imply
$\normF{E_i}\le(\rho_i+c_R\theta_i)\bu\norm{X_i}$.
Since $\norm{X_i}\le\norm X$, assembly gives
\[
\normF{E_{\rm pre}}^2=\sum_{i=1}^p\normF{E_i}^2
\le\bu^2\sum_{i=1}^p\psi_i^2\norm{X_i}^2
\le\Psi^2\bu^2\norm X^2.
\]
\end{proof}

\subsubsection{Postprocessing and the final factor product}

For either postprocessing choice, write
\begin{equation}
\widehat Q_{\rm pre}=\widehat Q_{\rm out}\widehat R_{\rm post}+E_{\rm post}.
\label{eq:post-rec-general}
\end{equation}
Global CholQR satisfies, by \eqref{eq:cholqr-local-estimates},
\begin{equation}
\normF{E_{\rm chol}}\le\chi_{\rm chol}\bu,
\qquad \chi_{\rm chol}=1.4n^2\kappa_{\rm pre}\sqrt{1.1}.
\label{eq:Echol-bound-explicit}
\end{equation}
For CBGS, the sequential projection residual has exactly the form used in
the BMGS part of Lemma~\ref{lem:projection-reconstruction}, with
$\widehat Q_i^{\rm pre}$ as input.  Each intermediate block has norm at
most $\theta_i^{\rm cbgs}\norm{\widehat Q_i^{\rm pre}}$, where
$\theta_1^{\rm cbgs}=1$ and $\theta_i^{\rm cbgs}=1.1$ for $i\ge2$.
Combining its projection residual with the local CholQR residual gives
\begin{equation}
\psi_i^{\rm cbgs}=3.6mb(i-1)+1.4b^2\mu_{\rm post}\theta_i^{\rm cbgs},
\qquad
\Psi_{\rm cbgs}=\left(\sum_{i=1}^p(\psi_i^{\rm cbgs})^2\right)^{1/2}.
\label{eq:Psi-post-def}
\end{equation}
The same block assembly as in Theorem~\ref{thm:pre-reconstruction}, now
using $\norm{\widehat Q_i^{\rm pre}}\le\sqrt{1.1}$, proves
$\normF{E_{\rm cbgs}}\le\sqrt{1.1}\Psi_{\rm cbgs}\bu$.
Thus
\begin{equation}
\normF{E_{\rm post}}\le\chi_{\rm post}\bu,
\qquad
\chi_{\rm post}=
\begin{cases}
\chi_{\rm chol},&\text{for CholQR},\\
\sqrt{1.1}\Psi_{\rm cbgs},&\text{for CBGS}.
\end{cases}
\label{eq:chi-post-def}
\end{equation}

\begin{theorem}[Reconstruction error of BSCQR]
\label{thm:BSCQR-reconstruction}
Assume the hypotheses of Theorem~\ref{thm:pre-orthogonality} and the corresponding
postprocessing hypotheses in Theorem~\ref{thm:BSCQR-chol-stability} or
\ref{thm:BSCQR-cbgs-stability}.  Form the final factor as
\begin{equation}
\widehat R_{\rm out}
=\operatorname{fl}(\widehat R_{\rm post}\widehat R_{\rm pre}).
\label{eq:Rout-def}
\end{equation}
Then
\begin{equation}
\normF{X-\widehat Q_{\rm out}\widehat R_{\rm out}}
\le\Omega\bu\norm X,\qquad
\Omega=1.14\Psi+\sqrt{n/0.9}\,\Gamma,\qquad
\Gamma=\chi_{\rm post}+1.573n^{3/2}.
\label{eq:BSCQR-reconstruction}
\end{equation}
\end{theorem}

\begin{proof}
For CBGS, $\sum_{j=0}^{p-1}j^2\le p^3/3$ and \eqref{eq:Psi-post-def}
give $\Psi_{\rm cbgs}\le(3.6/\sqrt3)mbp^{3/2}+1.54b^2\mu_{\rm post}\sqrt p$.
Since $mbp^{3/2}=mn\sqrt p$ and $b^2\sqrt p\le n(n+1)$,
\eqref{eq:dimension-smallness} and \eqref{eq:chi-post-def} give
\begin{equation}
\chi_{\rm post}\bu\le0.1,\qquad \Gamma\bu\le0.1+1.573/64<0.125.
\label{eq:reconstruction-smallness}
\end{equation}

The preprocessing residual and \eqref{eq:Qpre-basic-bounds} now yield
\begin{equation}
\normF{\widehat R_{\rm pre}}
\le\norm{\widehat Q_{\rm pre}^{\dagger}}
\normF{X-E_{\rm pre}}
\le\frac{\sqrt n+\Psi\bu}{\sqrt{0.9}}\norm X .
\label{eq:Rpre-bound-explicit}
\end{equation}
Both postprocessing theorems give
$\smin(\widehat Q_{\rm out})\ge\sqrt{0.9}$ and
$\norm{\widehat Q_{\rm out}}\le1.1$.
Applying the pseudoinverse to \eqref{eq:post-rec-general} therefore gives
\begin{equation}
\norm{\widehat R_{\rm post}}
\le\frac{\sqrt{1.1}+\chi_{\rm post}\bu}{\sqrt{0.9}}\le1.3.
\label{eq:Rpost-bound}
\end{equation}

Let $E_R=\widehat R_{\rm out}-\widehat R_{\rm post}\widehat R_{\rm pre}$.
The matrix product error bound gives
\begin{equation}
\begin{split}
\normF{E_R}
&\le\gamma_n\normF{\lvert\widehat R_{\rm post}\rvert
                               \lvert\widehat R_{\rm pre}\rvert}
\le\gamma_n\sqrt n\,\norm{\widehat R_{\rm post}}
                         \normF{\widehat R_{\rm pre}}\\
&\le1.43n^{3/2}\bu\normF{\widehat R_{\rm pre}} .
\end{split}
\label{eq:ER-bound-explicit}
\end{equation}
The factor $\sqrt n$ follows from
$\norm{\lvert R\rvert}\le\normF R\le\sqrt n\norm R$
for an $n\times n$ matrix.
Finally, the exact residual identity
\begin{equation}
X-\widehat Q_{\rm out}\widehat R_{\rm out}
=E_{\rm pre}+E_{\rm post}\widehat R_{\rm pre}-\widehat Q_{\rm out}E_R
\label{eq:final-residual-identity}
\end{equation}
and \eqref{eq:ER-bound-explicit} give
\[
\normF{X-\widehat Q_{\rm out}\widehat R_{\rm out}}
\le\Psi\bu\norm X+\Gamma\bu\normF{\widehat R_{\rm pre}} .
\]
Substituting \eqref{eq:Rpre-bound-explicit} and using
$1+\Gamma\bu/\sqrt{0.9}<1.14$ proves \eqref{eq:BSCQR-reconstruction}.
\end{proof}

For $m\ge n=pb$, \eqref{eq:Psi-unified-def} and \eqref{eq:BSCQR-reconstruction}
give $\Omega=O(mn^2/\sqrt b+c_{\rm eig}\sqrt n)$. For a fixed local eigensolver
and bounded block width, $c_{\rm eig}$ is uniformly bounded, so its
$O(\sqrt n)$ contribution is of lower order and
\[
\Omega=O(mn^2/\sqrt b).
\]
The experimental orthogonality measure uses the Frobenius norm and is
at most $\sqrt n$ times the spectral defect. The relative reconstruction
error measured below also satisfies the bound $\Omega\bu$, since its
denominator is $\normF X\ge\norm X$.

\section{Numerical Experiments}
\label{sec:numerical-experiments}

\subsection{Experimental Setup}
\label{subsec:experiment-setup}

All experiments use double precision arithmetic (\(\bu=2^{-53}\)) and
CUDA 12.4. The two systems pair a 40 GB NVIDIA A100 PCIe with an Intel
Xeon Gold 6248R and a 24 GB NVIDIA GeForce RTX 4090D with an Intel Xeon
Gold 6530, respectively. Matrix products and triangular solves use cuBLAS~\cite{nvidia-cublas}.
We compute the local SVQB eigendecompositions on the CPU with
\texttt{LAPACKE\_dsyevd}~\cite{intel-mkl} and the Cholesky factorizations on the GPU with
cuSOLVER~\cite{nvidia-cusolver}.

For the condition number and runtime sweeps, we form \(X=U\Sigma V^\top\). We obtain \(U\) and
\(V\) by applying Householder QR in MAGMA to matrices of sizes
\(m\times n\) and \(n\times n\) with uniform pseudorandom entries in
\([0,1]\). For a prescribed condition number \(\kappa_X\), we set
\(\sigma_j=\kappa_X^{-(j-1)/(n-1)}\), so the singular values decrease
geometrically from \(1\) to \(1/\kappa_X\). For the
computed factors \(Q\in\R^{m\times r}\) and \(R\in\R^{r\times n}\),
we measure loss of orthogonality and relative reconstruction error by
\begin{equation}
  \mathrm{orth}(Q)=\normF{Q^\top Q-I_r},\qquad
  \mathrm{res}(Q,R)=\frac{\normF{X-QR}}{\normF X}.
  \label{eq:exp-error}
\end{equation}

The BSCQR truncation parameters are \(\theta_{\rm abs}=64\bu\) and
\(\theta_{\rm rel}=10^{-14}\) throughout.
Postprocessing uses global CholQR for \(r<100\) and one CBGS sweep
otherwise. We fix \(b=32\) on both GPUs for the accuracy and rank tests.
For timing and profiling, both BSCQR variants use the same width on a given
GPU. Let \(e(n)=2(\lfloor n/6\rfloor+1)\). We use
\[
 b_{\rm A100}=
 \begin{cases}
 e(n),& n<100,\\
 \min\{2^{\lfloor\log_2(n/3)\rfloor},128\},& n\ge100,
 \end{cases}
 \qquad b_{\rm 4090D}=\min\{e(n),32\}.
\]

We compare against CholQR2~\cite{fukaya2014cholqr2},
shiftedCholQR3~\cite{fukaya2020shifted}, CBGS2~\cite{tomas2019cholgs},
Householder QR with explicit formation of \(Q\) in cuSOLVER,
and rand-CholQR~\cite{higgins2025randcholqr}. Our rand-CholQR implementation applies
CountSketch by atomic addition with \(p_1=\lceil 8.24(n^2+n)\rceil\) rows,
then a dense Gaussian sketch whose row count is the smallest even integer
at least \(\max\{n,74.3\log(p_1)\}\). We use the shift
\(\bu\normF{X}^2\) for shiftedCholQR3. In the accuracy and rank tests,
CBGS2 uses the same width \(b=32\) as BSCQR.

Like BSCQR, CBGS2 alternates block projections with local normalization.
For a fair timing comparison, we tune the CBGS2 block width separately for
each GPU and column count. Among three candidates evaluated at
\(\kappa_X=10^6\) and \(10^{12}\), we select the width with the lowest
geometric mean of the two mean runtimes, requiring full rank and both errors
in \eqref{eq:exp-error} below \(10^{-12}\) in every trial (Table~\ref{tab:cbgs-widths}).

Each timed factorization forms an explicit basis and reconstruction factor.
For the runtime comparisons in Section~\ref{subsec:performance}, each method
factors the same input three consecutive times after one warmup. If a qualifying
method's sample standard deviation exceeds \(8\%\) of its mean runtime,
we use the first subsequent round in which all methods meet this limit.
We report the mean runtime and the maximum of each error from the same round.
Timing excludes
matrix and sketch generation, input restoration, and error evaluation.

\begin{table}[!htb]
\centering
\caption{CBGS2 block widths used in both timing sweeps. Calibration at
\(m=10^6\) used three trials per width and condition number.}
\label{tab:cbgs-widths}
\small
\setlength{\tabcolsep}{4.3pt}
\begin{tabular}{@{}l*{11}{r}@{}}
\toprule
Columns \(n\) & 50 & 100 & 200 & 300 & 400 & 500 & 600 & 700 & 800 & 900 & 1000\\
\midrule
A100 & 25 & 48 & 64 & 128 & 128 & 128 & 128 & 128 & 128 & 128 & 256\\
RTX 4090D & 25 & 32 & 32 & 64 & 32 & 32 & 32 & 32 & 32 & 32 & 64\\
\bottomrule
\end{tabular}
\end{table}

\subsection{Accuracy and Rank Recovery}
\label{subsec:accuracy-kappa}

\begin{figure}[!htb]
\centering
\includegraphics[width=0.90\linewidth]{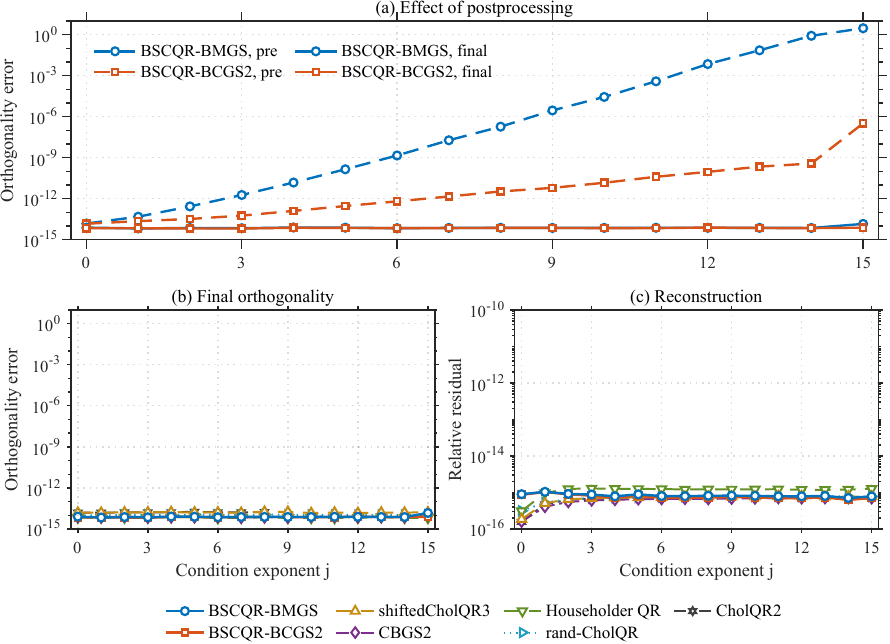}
\caption{Accuracy on the A100 for \(10^6\times200\) matrices. The horizontal
coordinate is the exponent \(j=\log_{10}\kappa_X\). Panel (a)
compares BSCQR orthogonality before and after postprocessing. Panels (b)
and (c) show the final errors from \eqref{eq:exp-error} for all methods.
All vertical axes are logarithmic, with identical limits for (a) and (b).
CholQR2 fails for \(\kappa_X\ge10^9\). The other six methods complete the
factorization at all 16 condition numbers.}
\label{fig:kappa-accuracy}
\end{figure}

We vary \(\kappa_X=10^j\), \(j=0,\ldots,15\), for \(10^6\times200\)
matrices (Figure~\ref{fig:kappa-accuracy}).

Both variants retain all 200 columns on both GPUs. Their intermediate
bases differ most at the largest condition number
(Figure~\ref{fig:kappa-accuracy}(a)). At \(\kappa_X=10^{15}\) on the A100,
the intermediate Frobenius orthogonality error is \(2.99\) for BSCQR-BMGS and
\(3.31\times10^{-7}\) for BSCQR-BCGS2. Postprocessing reduces
these errors to \(1.45\times10^{-14}\) and \(7.70\times10^{-15}\),
respectively. The smallest and largest eigenvalues of the BSCQR-BMGS
intermediate Gram matrix are \(0.00450\) and \(1.996\), giving a basis
condition number of about \(21\). A single CBGS sweep thus restores
orthogonality even with a spectral defect of about \(0.996\), nearly ten
times the sufficient bound \(0.1\) used in the postprocessing analysis.
The 200 columns form six blocks of 32 and a final block of eight,
extending the experiment beyond the equal-width setting of
Section~\ref{sec:stability-bscqr}.
For both variants the relative
reconstruction error stays below \(1.1\times10^{-15}\) throughout the
sweep on both GPUs.

We compare all seven methods on the same \(10^6\times100\) matrices
with prescribed ranks \(r=1,5,10,20,30,40,50,60,70,80,90,95,100\).
Starting from uniform pseudorandom entries, we select \(101-r\) columns
and replace them with copies of the first selected column.

All seven methods factor the full rank control on both GPUs. On each
of the 12 inputs with duplicate columns, BSCQR-BMGS and BSCQR-BCGS2
return exactly \(r\) basis vectors and reconstruct all 100 columns
with relative error below \(2.1\times10^{-15}\) (Table~\ref{tab:accuracy-rank}).
For \(r=1\), the relative criterion retains one direction from the first
32 identical columns. The absolute criterion discards each of the three
remaining residual blocks, although each has one eigenvalue above its
relative cutoff. The projection coefficients along the first basis
vector represent all the remaining input columns.

Unpivoted Householder QR also reconstructs every input, with relative
error below \(2.8\times10^{-15}\), and returns a \(Q\) with 100 columns in every case.
CholQR2, shiftedCholQR3 and CBGS2 encounter a failed Cholesky
factorization on all 12 inputs. For shiftedCholQR3 the failure occurs
in an unshifted pass. The rand-CholQR implementation reports Cholesky
failure in 9 cases on the A100 and 10 on the RTX 4090D. Its error
metrics are nonfinite in the remaining cases.

\begin{table}[!htb]
\centering
\caption{Maximum errors for the two BSCQR variants with \(b=32\).
The condition number sweep uses \(n=200\). For \(n=100\), we report the
maximum errors and count correct ranks over the 12 inputs with duplicate
columns and the full rank control.}
\label{tab:accuracy-rank}
\small
\setlength{\tabcolsep}{4.5pt}
\begin{tabular}{@{}ll cc cc c@{}}
\toprule
& & \multicolumn{2}{c}{Condition number sweep} & \multicolumn{3}{c}{Prescribed rank} \\
\cmidrule(lr){3-4}\cmidrule(l){5-7}
GPU & Method & \(\mathrm{orth}\) & \(\mathrm{res}\) &
\(\mathrm{orth}\) & \(\mathrm{res}\) & Correct rank \\
\midrule
A100 & BSCQR-BMGS  & \(1.45\times10^{-14}\) & \(1.04\times10^{-15}\) & \(1.11\times10^{-14}\) & \(2.00\times10^{-15}\) & 13/13 \\
     & BSCQR-BCGS2 & \(7.91\times10^{-15}\) & \(1.02\times10^{-15}\) & \(1.19\times10^{-14}\) & \(7.88\times10^{-16}\) & 13/13 \\
\addlinespace
RTX 4090D & BSCQR-BMGS  & \(1.44\times10^{-14}\) & \(1.05\times10^{-15}\) & \(6.50\times10^{-15}\) & \(2.04\times10^{-15}\) & 13/13 \\
          & BSCQR-BCGS2 & \(1.24\times10^{-14}\) & \(1.01\times10^{-15}\) & \(6.10\times10^{-15}\) & \(7.89\times10^{-16}\) & 13/13 \\
\bottomrule
\end{tabular}
\end{table}

\FloatBarrier
\subsection{Runtime as the Matrix Dimensions Increase}
\label{subsec:performance}

\begin{figure}[!htbp]
\centering
\includegraphics[width=0.97\linewidth]{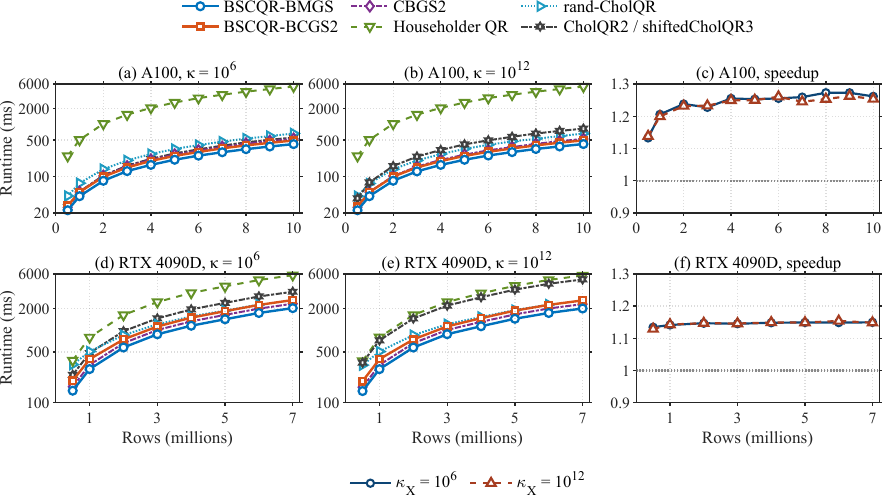}
\caption{Runtime versus row count at \(n=200\). Mean times use a logarithmic
vertical scale. The right panels show the fastest qualifying baseline time
divided by the BSCQR-BMGS time. Ratios above one favor BSCQR-BMGS.
The Cholesky QR curve shows CholQR2 at \(\kappa_X=10^6\) and shiftedCholQR3
at \(10^{12}\). On the RTX 4090D, rand-CholQR exhausts memory at seven
million rows. At eight million, the two \(m\times n\) arrays used for
factorization and residual evaluation exceed available device memory.}
\label{fig:runtime-rows}
\end{figure}

We vary \(m\) at \(n=200\) and \(n\) at \(m=10^6\). Row counts start at
half a million, then run from one to ten million in steps of one million
on the A100 and to seven million on the RTX 4090D. Table~\ref{tab:cbgs-widths}
gives the eleven column counts. At each size we compare both BSCQR
variants with CBGS2, Householder QR, rand-CholQR, and either CholQR2
at \(\kappa_X=10^6\) or shiftedCholQR3 at \(\kappa_X=10^{12}\).
A method qualifies if it returns full rank and both errors are below
\(10^{-12}\) in every reported trial.

The only matrix size shared by the row and column sweeps is \(10^6\times200\).
Together the sweeps cover 21 distinct sizes on the A100 and 18 on the
RTX 4090D, each tested at both condition numbers. BSCQR-BMGS achieves the
shortest qualifying mean time in all 42 A100 cases and in 34 of the 36
RTX 4090D cases. With the block
widths chosen for timing, both variants retain full rank throughout. Their
largest orthogonality errors are \(5.95\times10^{-13}\) on the A100 and
\(3.17\times10^{-14}\) on the RTX 4090D. Relative reconstruction errors
remain below \(1.52\times10^{-15}\) on both devices.

Increasing the row count lengthens the inner products and block updates
but leaves the number of projections and the sizes of the local Gram
matrices fixed. The times for both variants consequently grow approximately
linearly with \(m\), as predicted by
\eqref{eq:flops-bscqr-bmgs}--\eqref{eq:flops-bscqr-bcgs2}.
For example, increasing \(m\) from one million to ten million on the A100
raises the BSCQR-BMGS time from about \(42\) to \(420\)--\(421\)~ms.
CBGS2 is the fastest baseline at every tested row count on both GPUs.
At ten million rows on the A100 it takes \(528\)--\(529\)~ms, giving
BSCQR-BMGS a speedup of \(1.25\)--\(1.26\). On the RTX 4090D the speedup
stays between \(1.13\) and \(1.15\) across the row sweep
(Figure~\ref{fig:runtime-rows}).

\begin{figure}[!htbp]
\centering
\includegraphics[width=0.97\linewidth]{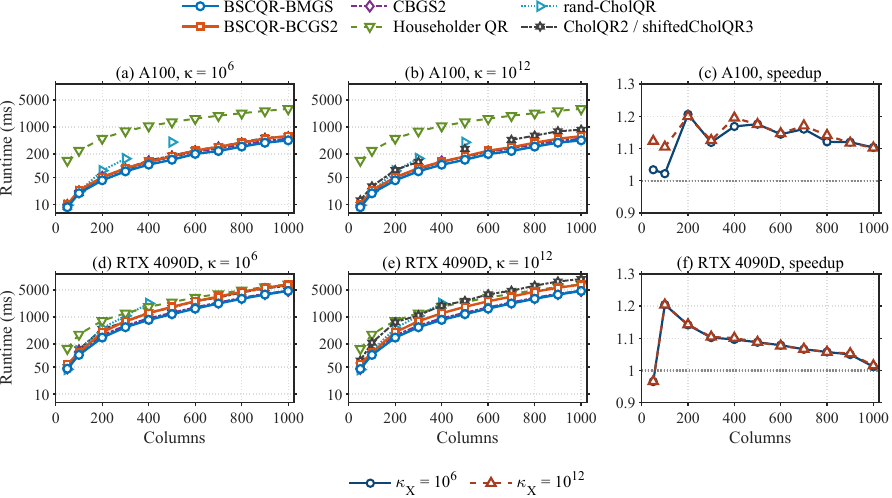}
\caption{Runtime versus column count at \(m=10^6\). Mean times use a
logarithmic vertical scale. The right panels show the speedup over the
fastest qualifying baseline, as in Figure~\ref{fig:runtime-rows}.
With the shift in Section~\ref{subsec:experiment-setup}, shiftedCholQR3
fails on the A100 at 400 and 600 columns for
\(\kappa_X=10^{12}\), and rand-CholQR exceeds the orthogonality tolerance at
400 columns for both condition numbers. The rand-CholQR implementation
exhausts device memory above 500 columns on the A100 and 400 on the RTX
4090D as its dense Gaussian sketch grows.}
\label{fig:runtime-columns}
\end{figure}

BSCQR-BMGS is fastest at every tested column count on the A100 and from
100 columns onward on the RTX 4090D (Figure~\ref{fig:runtime-columns}).
At 50 columns on the RTX 4090D, rand-CholQR takes about \(3\%\) less time
than BSCQR-BMGS at both condition numbers. On the A100, CholQR2 is
the fastest baseline at 50 and 100 columns for \(\kappa_X=10^6\).
For \(\kappa_X=10^{12}\), CBGS2 leads the baselines at 50 columns and
rand-CholQR at 100. From 200 columns onward, CBGS2 is the fastest baseline
at both condition numbers. At 500 columns on the
A100, BSCQR-BMGS takes about \(142\)~ms at either condition number,
compared with \(167\)~ms for CBGS2. At 1000 columns the respective times
are about \(453\) and \(499\)--\(500\)~ms, a speedup of \(1.10\).

On the RTX 4090D the speedup of BSCQR-BMGS over CBGS2 falls from \(1.20\)
at 100 columns to \(1.01\)--\(1.02\) at 1000 columns. Both methods use
four blocks of nominal width 32 at 100 columns. At 1000 columns, CBGS2
uses 16 blocks of nominal width 64 and BSCQR-BMGS uses 32 of nominal
width 32. As the block count grows, the projections and updates common
to both methods account for more of the work. Their local normalizations
thus account for a smaller share, consistent with the narrowing runtime gap.

\FloatBarrier
\subsection{Factorization Time by Stage and Kernel}
\label{subsec:profile}

\begin{figure}[!htb]
\centering
\includegraphics[width=\linewidth]{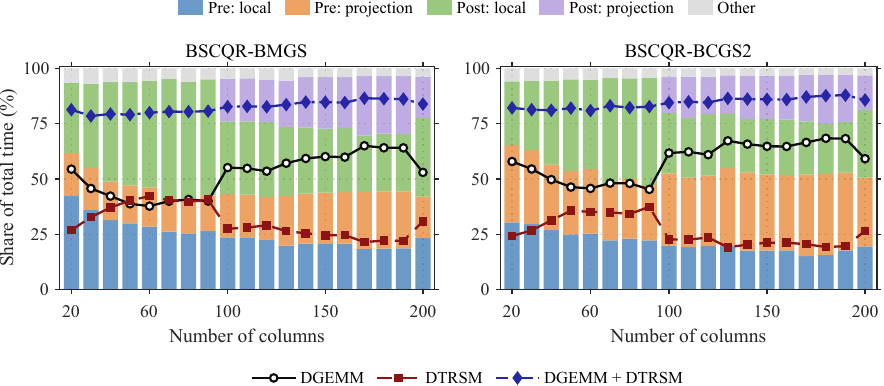}
\caption{A100 profiles at \(m=10^6\) and \(\kappa_X=10^6\).
In the stacked bars, \emph{Pre} and \emph{Post} denote preprocessing and
postprocessing. \emph{Local} denotes SVQB normalization in preprocessing
and CholQR in postprocessing. \emph{Projection} includes the block
projections and their updates, and \emph{Other} is the remaining
factorization time. The lines show the fractions of total time spent in
DGEMM, DTRSM, and the two kernels combined across all stages.}
\label{fig:stages-a100}
\end{figure}

Below 100 columns, postprocessing uses global CholQR, counted under
\emph{Post: local} in Figure~\ref{fig:stages-a100}. From 100 columns
onward, both stages project between blocks. At fixed width, each
additional block must be orthogonalized against a longer basis, so
projections generally take a larger share of total time. On the
RTX 4090D (\(b=32\)), this share rises from \(48.6\%\) to \(64.4\%\)
for BSCQR-BMGS between 100 and 200 columns. On the A100, doubling \(b\)
from 32 to 64 between 190 and 200 columns reduces the block count from
six to four. Local normalization in the two stages then accounts for
\(58.8\%\) of BSCQR-BMGS time, up from \(44.7\%\).

At 200 columns on the A100, preprocessing projections take \(15.8\)~ms
in BSCQR-BCGS2 and \(8.0\)~ms in BSCQR-BMGS. Both spend about
\(8.0\)~ms on postprocessing projections, so the extra preprocessing
sweep accounts for most of the runtime difference.

Across both variants, matrix multiplication (DGEMM) and triangular solves
(DTRSM) together account for \(78.5\%\)--\(87.9\%\) of total time on the
A100 and more than \(95\%\) on the RTX 4090D.

\FloatBarrier
\section{Conclusion}
\label{sec:conclusion}

BSCQR-BMGS and BSCQR-BCGS2 orthogonalize tall-skinny matrices by block
Gram--Schmidt projection, SVQB normalization, and Cholesky QR refinement.
An absolute criterion discards residual blocks of negligible norm relative
to their input blocks. A relative Gram eigenvalue cutoff selects directions
within surviving blocks. Both algorithms retain projection coefficients
for all input columns.

In exact arithmetic, the squared Frobenius reconstruction error equals
the sum of the discarded Gram eigenvalues. For full rank inputs with
equal block widths and no truncation, Section~\ref{sec:stability-bscqr}
gives sufficient conditions involving an upper bound \(\kappa\) on the block
condition numbers and the separation of each block from the preceding span. Under these
conditions, the intermediate orthogonality error is \(O(\bu\kappa^2)\).
Global CholQR or one CBGS sweep then yields \(O(\bu)\) spectral
orthogonality and relative normwise reconstruction errors.

The second preprocessing sweep in BSCQR-BCGS2 improved intermediate
orthogonality on the most ill-conditioned inputs. Each variant retained
all 200 columns up to \(\kappa_X=10^{15}\) on both GPUs, with final
Frobenius orthogonality errors below \(1.5\times10^{-14}\). Both recovered
every prescribed rank in the duplicate-column tests with relative
reconstruction errors below \(2.1\times10^{-15}\). BSCQR-BMGS used one
preprocessing sweep and achieved the shortest qualifying mean time in
76 of 78 configurations.

Future work will extend the floating point orthogonality and reconstruction
bounds to truncation, assess time to convergence with BSCQR in block
eigensolvers such as GCGE~\cite{li2023gcge}, and study how communication
in block projections affects multi-GPU scalability.

\section*{Acknowledgments}

This work was supported by the Strategic Priority Research Program of the
Chinese Academy of Sciences (XDB0620203, XDA0480504, XDB0640000, XDB0640300),
the National Natural Science Foundation of China (12331015), the Science
Challenge Project (TZ2025007), and the National Center for Mathematics and
Interdisciplinary Science, CAS.

The authors used ChatGPT and Codex to organize the manuscript, polish its
prose, check derivations, and prepare scripts for the numerical experiments.

\begingroup
\small
\bibliographystyle{plain}
\bibliography{bscqr_references}
\endgroup

\end{document}